\documentclass[12pt,reqno]{amsart}
\usepackage[margin=0.92in]{geometry}
\usepackage{amsmath,amssymb,mathtools,microtype}
\usepackage[hidelinks]{hyperref}

\newcommand{\PSL}{\operatorname{PSL}}

\newcommand{\PSp}{\operatorname{PSp}}
\newcommand{\Sz}{\operatorname{Sz}}
\newcommand{\rad}{\operatorname{rad}}
\newcommand{\ord}{\operatorname{ord}}

\newtheorem{theorem}{Theorem}[section]
\newtheorem{proposition}[theorem]{Proposition}
\newtheorem{lemma}[theorem]{Lemma}
\newtheorem{corollary}[theorem]{Corollary}
\theoremstyle{remark}
\newtheorem{remark}[theorem]{Remark}

\title{Finite Simple $C_{pp}$-Groups for Arbitrary Primes}

\author[W. J. Shi]{Wujie Shi}
\address{School of Mathematics and Artificial Intelligence, Chongqing University of Arts and Sciences, Chongqing 402160, P. R. China; and School of Mathematical Sciences, Suzhou University, Suzhou 215006, P. R. China}
\email{shiwujie@outlook.com}

\author[Y. Yang]{Yong Yang}
\address{Department of Mathematics, Texas State University, San Marcos, TX 78666, USA}
\email{yang@txstate.edu}

\date{November 29, 2026}

\begin{document}

\begin{abstract}
For an odd prime $p$, the classification of finite nonabelian simple $C_{pp}$-groups reduces to determining which nonprincipal order components are powers of $p$.  The prime-power equations arising from the Suzuki groups and the Ree groups are determined, as are the equations for $\Phi_n(q)$ with $n\in\{3,6,9,12,18,24\}$, the normalized prime-index factors for $r=5,7,11,13,17$, and the normalized $E_6$ factors $\Phi_9(q)/3$ and $\Phi_{18}(q)/3$.  For the $E_8$ factors $\Phi_{15}(q)$, $\Phi_{20}(q)$ and $\Phi_{30}(q)$, proper prime powers are excluded in characteristic below $300$, and strong restrictions are obtained in general.  The identity $239^2+1=2\cdot13^4$ also gives two simple $C_{13,13}$-groups omitted from the earlier restricted classification.
\end{abstract}

\maketitle

\section{Introduction}
Throughout, $p$ denotes a prime and all groups are finite.  A group $G$ is a $C_{pp}$-group if
\[
 C_G(x)\text{ is a }p\text{-group for every nonidentity }p\text{-element }x\in G.
\]
Equivalently, $G$ has no element of order $pr$ with $r\ne p$ prime.

For $p=2$ this condition occurs in the theory of CIT-groups, whose nonsolvable members were classified by Suzuki \cite{Suzuki}; for $p=3$ the simple $C_{33}$-groups were determined by Arad \cite{Arad}.  Chen and the first author \cite{ChenShi}, using the classification of finite simple groups and the prime-graph tables of Williams \cite{Williams} and Kondrat'ev \cite{Kondratev}, classified the simple $C_{pp}$-groups under the arithmetic hypothesis
\begin{equation}\label{eq:oldrestriction}
 p=2^\alpha3^\beta+1,\qquad \alpha,\beta\ge0.
\end{equation}
A later master's thesis \cite{LiThesis} considered the analogous condition $p=2^\alpha5^\beta+1$, but several exponential Diophantine equations remained.

The restriction \eqref{eq:oldrestriction} is number-theoretic rather than group-theoretic.  For a nonabelian simple group $S$, the $C_{pp}$ condition is equivalent to $p$ being an isolated vertex of the Gruenberg--Kegel graph $\Gamma(S)$.  When $p$ is odd, $\{p\}$ is a nonprincipal component.  Hence the unrestricted classification is governed by a concrete arithmetic question: which nonprincipal order components are powers of a single prime?

Most of the resulting equations can be treated uniformly.  The Suzuki and Ree families are determined completely.  The same is true for the factors $(q^{2^m}+1)/d$, the unnormalized factors $\Phi_n(q)$ for $n\in\{3,6,9,12,18,24\}$, the normalized prime-index factors $\Phi_r(\pm q)/r$ for $r=5,7,11,13,17$, and the normalized $E_6$ factors $\Phi_9(q)/3$ and $\Phi_{18}(q)/3$.  The identity
\[
239^2+1=2\cdot13^4
\]
gives two simple $C_{13,13}$-groups missing from the earlier restricted table.

The remaining fixed-index questions are sharply confined.  At index $19$, a proper power of $\Phi_{19}(q)/19$ or $\Phi_{38}(q)/19$ must be a square and must satisfy the congruence conditions of Proposition~\ref{prop:normalized19residue}.  For the three $E_8$ factors $\Phi_{15}(q)$, $\Phi_{20}(q)$ and $\Phi_{30}(q)$, the exponent is odd, the field degree is restricted, and all proper prime powers are excluded when the defining characteristic is below $300$.

Thus exactly five fixed-index equations remain unresolved: the two normalized index-$19$ square equations and the three $E_8$ equations.  Two additional fixed-index equations, $\Phi_3(q)/3$ and $\Phi_6(q)/3$, are reduced to explicit Pell parametrizations with primality conditions.  The variable-index Nagell--Ljunggren families for higher-rank linear and unitary groups form a separate problem and are not included in the count of five.  Section~\ref{sec:residual} gives the precise list.

Our main reduction and the completed families are summarized in the following theorem.  Here and below $q$ is a prime power.  We write $\rad(a)$ for the product of the distinct prime divisors of $a$, with $\rad(1)=1$, and $\ord_p(s)$ for the multiplicative order of $s$ modulo $p$.

\begin{theorem}\label{thm:main}
Let $S$ be a finite nonabelian simple group and let $p$ divide $|S|$.
\begin{enumerate}
\item[(a)] $S$ is a $C_{pp}$-group if and only if $p$ is an isolated vertex of $\Gamma(S)$.  If $p$ is odd, this is equivalent to saying that a nonprincipal order component of $S$ is a power of $p$.
\item[(b)] For $p\ge5$, the alternating group $A_n$ is a $C_{pp}$-group if and only if $p\le n\le p+2$.  The groups $A_5$ and $A_6$ are the alternating $C_{33}$-groups.
\item[(c)] Suppose $p$ is odd and let $q\ge4$.  Then $\PSL_2(q)$ is a $C_{pp}$-group if and only if one of the following holds:
\begin{enumerate}
\item[(i)] $q=p^m$;
\item[(ii)] $q$ is even and $q\pm1=p^a$; then $a=1$, except for $q+1=9=3^2$;
\item[(iii)] $q$ is an odd prime and $q=2p^a\pm1$;
\item[(iv)] $q=3^k$ with $k\ge3$ odd and $(3^k-1)/2=p^a$; then either $a=1$ or $(k,p,a)=(5,11,2)$;
\item[(v)] $q=s^{2j}$ with $s$ an odd prime and $s^{2j}+1=2p^a$; if $a\ge3$, then $(q,p,a)=(239^2,13,4)$, while $a=2$ is the negative Pell equation $s^{2j}-2p^2=-1$.
\end{enumerate}
\item[(d)] Let $m\ge1$, $d\in\{1,2\}$, and suppose $(q^{2^m}+1)/d=p^a$ with $p$ odd.  If $q$ is even, then $d=1$ and $a=1$.  If $q$ is odd, then $d=2$; for $m\ge2$ one has $a=1$.  For $m=1$, the only exponent $a\ge3$ is $a=4$ with $(q,p)=(239,13)$, while $a=2$ is the negative Pell equation $q^2-2p^2=-1$.
\item[(e)] If $\Phi_n(q)=p^a$ with $n\in\{3,6,9,12,18,24\}$, then $a=1$, except for $\Phi_6(19)=7^3$.
\item[(f)] For the Suzuki and Ree factors occurring as nonprincipal components, every prime-power value is prime except
\[
 32-\sqrt{64}+1=25=5^2
\]
in $\Sz(32)$.
\item[(g)] For $r\in\{5,7,11,13,17\}$ and an integer $x$ with $|x|>1$ and $x\equiv1\pmod r$, the number $\Phi_r(x)/r$ is never a proper power.  For $r=19$, a proper-power value of the same quotient must be a square.  The normalized factors $\Phi_9(q)/3$ and $\Phi_{18}(q)/3$ have no proper-power values.
\item[(h)] If $s$ is prime and $\Phi_{20}(s^f)=p^a$, then
\[
 f=2^i5^j,\qquad \ord_p(s)=20f,\qquad
 a\text{ is odd},\qquad a\rad(a)\mid s-1.
\]
In particular, $s<300$ implies $a=1$.
\item[(i)] If $n\in\{15,30\}$ and $\Phi_n(s^f)=p^a$ with $s$ prime, then $\rad(f)\mid n$, $\ord_p(s)=nf$, $a$ is odd and $a\rad(a)\mid s-1$. In particular, $s<300$ implies $a=1$.
\item[(j)] For $r\in\{5,7,11,13,17,19\}$ and an integer $x>1$, the only proper-power value of $\Phi_r(x)$ is $\Phi_5(3)=11^2$.  For every odd prime $r$ and integer $q>1$, the number $\Phi_{2r}(q)$ is not a square.
\end{enumerate}
\end{theorem}

The exceptional solution $239^2+1=2\cdot13^4$ gives a correction to the old $p=13$ table.

\begin{theorem}\label{thm:p13}
The groups $\PSp_4(239)$ and $\PSL_2(239^2)$ are simple $C_{13,13}$-groups.  In both cases the relevant order component is $13^4$.
\end{theorem}

\section{The prime-graph reduction}
For a finite group $G$, the Gruenberg--Kegel graph $\Gamma(G)$ has the prime divisors of $|G|$ as vertices, with distinct primes $r,s$ adjacent if and only if $G$ has an element of order $rs$.  Let $\pi_1,\ldots,\pi_t$ be the connected components, with $2\in\pi_1$ when $|G|$ is even.  The order components are the $\pi_i$-parts of $|G|$; those with $i\ge2$ are nonprincipal.

\begin{proposition}\label{prop:graph}
Let $S$ be a finite nonabelian simple group and let $p$ divide $|S|$.  The following are equivalent:
\begin{enumerate}
\item $S$ is a $C_{pp}$-group;
\item $S$ has no element of order $pr$ for any prime $r\ne p$;
\item $\{p\}$ is a connected component of $\Gamma(S)$.
\end{enumerate}
If $p$ is odd, the component $\{p\}$ is nonprincipal.
\end{proposition}

\begin{proof}
If $C_S(x)$ is a $p$-group for every nonidentity $p$-element $x$, then an element of order $pr$ cannot exist: its $p$-part would centralize its $r$-part.  Conversely, if $C_S(x)$ is not a $p$-group for some nonidentity $p$-element $x$, then $C_S(x)$ contains an element $y$ of prime order $r\ne p$; a suitable power of $xy$ has order $pr$.  This proves the first two equivalences.  The final assertion follows because $2$ lies in the principal component.
\end{proof}

Thus the classification of simple $C_{pp}$-groups is equivalent, for odd $p$, to deciding which nonprincipal order components are prime powers.  The required group-theoretic information comes from the corrected tables of Williams \cite{Williams}, Kondrat'ev \cite{Kondratev}, Iiyori--Yamaki \cite{IiyoriYamaki}, Chen--Shi \cite{ChenShi}, the recomputed tables of order components in Kondrat'ev--Mazurov \cite[Tables~1--3]{KondratevMazurov}, and the adjacency criteria of Vasil'ev--Vdovin \cite{VasilievVdovin1,VasilievVdovin2}.

\section{Alternating groups}
\begin{proposition}\label{prop:alternating}
Let $n\ge5$ and let $p$ be an odd prime with $p\le n$.  Then $A_n$ is a $C_{pp}$-group if and only if either $p\ge5$ and $p\le n\le p+2$, or $p=3$ and $n\in\{5,6\}$.
\end{proposition}

\begin{proof}
For $p\ge5$, if $n\ge p+3$, a disjoint $p$-cycle and $3$-cycle give an element of order $3p$.  If $n\le p+2$, no disjoint cycle of odd prime length different from $p$ fits with a $p$-cycle, while an even permutation of order $2p$ needs a $p$-cycle together with two transpositions and therefore at least $p+4$ points.  Hence $p\le n\le p+2$ is exactly the required range.  For $p=3$, the groups $A_5$ and $A_6$ satisfy the condition, whereas $A_7$ contains $(1\ 2\ 3)(4\ 5)(6\ 7)$ of order $6$.
\end{proof}

\section{Diophantine tools}
The following classical results will be used.  Unless stated otherwise, variables in Diophantine equations are integers, and exponents and bases of perfect powers are positive.

\begin{lemma}[Nagell--Ljunggren \cite{Nagell,Ljunggren3}]\label{lem:phi3}
The equation $x^2+x+1=y^n$ with $x\ge2$ and $n\ge2$ has the unique solution $(x,y,n)=(18,7,3)$.  Consequently $x^2-x+1=y^n$ with $x\ge3$ has the unique solution $(19,7,3)$.
\end{lemma}

\begin{lemma}[\cite{Ljunggren1,Cohn}]\label{lem:x2plus1}
The equation $x^2+1=2y^n$ with $x>1$ and $n\ge3$ has the unique solution $(x,y,n)=(239,13,4)$.  The square case $x^2+1=2y^2$ is the negative Pell equation, and $x^4+1=2y^2$ has only the trivial solution $x=y=1$.
\end{lemma}

\begin{lemma}[Ljunggren \cite{Ljunggren2}]\label{lem:reeeq}
If $n\ge3$ is odd, then $3x^2+1=4y^n$ has no solution with $y>1$.
\end{lemma}

\begin{lemma}[Mih\u{a}ilescu \cite{MihailescuCatalan}]\label{lem:catalan}
The only solution of $X^u-Y^v=1$ with $X,Y,u,v\ge2$ is $3^2-2^3=1$.
\end{lemma}

\begin{lemma}[LTE]\label{lem:lte}
Let $r$ be an odd prime and $k\ge1$.  If $r\mid x-1$, then
\[
 v_r\!\left(\frac{x^k-1}{x-1}\right)=v_r(k).
\]
If $k$ is odd and $r\mid x+1$, then
\[
 v_r\!\left(\frac{x^k+1}{x+1}\right)=v_r(k).
\]
\end{lemma}

\section{Two-dimensional linear groups and the factors \texorpdfstring{$(q^{2^m}+1)/d$}{(q raised to 2 raised to m, plus 1)/d}}
\begin{theorem}\label{thm:psl2}
Let $q\ge4$ and let $p$ be an odd prime dividing $|\PSL_2(q)|$.  Then $\PSL_2(q)$ is a $C_{pp}$-group exactly in the cases listed in Theorem~\ref{thm:main}(c).
\end{theorem}

\begin{proof}
The relevant order components are $q$ and $q\pm1$ when $q$ is even, and $q,(q-1)/2,(q+1)/2$ when $q$ is odd, apart from the familiar small coincidences.  Thus we must solve
\[
 q=p^m\quad\text{or}\quad \frac{q\pm1}{(2,q-1)}=p^a.
\]
The defining-characteristic case gives (i).

Let $q=2^k$.  If $2^k\pm1=p^a$ with $a\ge2$, Lemma~\ref{lem:catalan} gives only $2^3+1=3^2$, proving (ii).

Now let $q=s^k$ with $s$ odd.  If $k=1$, we obtain (iii).  Suppose $k\ge2$.  For even $k$, the minus sign is impossible because $s^k-1$ has $2$-adic valuation at least $3$.  For the plus sign, write $X=s^{k/2}$; then $X^2+1=2p^a$.  Lemma~\ref{lem:x2plus1} gives the exceptional fourth power $X=239$, and the square case is the negative Pell equation.  This is (v).

Let $k\ge3$ be odd.  For the minus sign,
\[
 s^k-1=(s-1)\frac{s^k-1}{s-1}=2p^a.
\]
The second factor $R$ is odd.  If $(s-1)/2>1$, then both $(s-1)/2$ and $R$ are powers of $p$.  By Lemma~\ref{lem:lte},
\[
 R=p^{v_p(k)}\le k,
\]
contrary to $R=1+s+\cdots+s^{k-1}>k$.  Hence $s=3$ and $(3^k-1)/2=p^a$.  If $a>1$, Corollary~1 of \cite{BMR} gives $(k,p,a)=(5,11,2)$, proving (iv).

For the plus sign, $(s+1)/2>1$ and $U=(s^k+1)/(s+1)>k$.  If $(s^k+1)/2=p^a$, both factors are powers of $p$, and LTE again gives $U=p^{v_p(k)}\le k$, a contradiction.
\end{proof}

\begin{theorem}\label{thm:power2}
Let $q$ be a prime power, $m\ge1$, $d\in\{1,2\}$, and suppose
\[
 \frac{q^{2^m}+1}{d}=p^a
\]
with $p$ odd.  Then the conclusions of Theorem~\ref{thm:main}(d) hold.
\end{theorem}

\begin{proof}
If $q$ is even, then $d=1$.  A proper power would give two perfect powers differing by one, contrary to Lemma~\ref{lem:catalan}.

Let $q$ be odd.  Since $q^{2^m}+1\equiv2\pmod4$, one must have $d=2$.  Set $X=q^{2^{m-1}}$.  Then
\[
 X^2+1=2p^a.
\]
If $a\ge3$, Lemma~\ref{lem:x2plus1} gives $X=239$, hence $m=1$, $q=239$, $p=13$ and $a=4$.  If $a=2$ and $m\ge2$, then $X$ is a square and Lemma~\ref{lem:x2plus1} excludes the solution.  For $m=1$ the square case is exactly $q^2-2p^2=-1$.
\end{proof}

\begin{proof}[Proof of Theorem~\ref{thm:p13}]
For $q=239$,
\[
 \frac{q^2+1}{2}=13^4.
\]
This is a nonprincipal order component of $\PSp_4(q)$, and $13\nmid q^2-1$.  Proposition~\ref{prop:graph} gives that $\PSp_4(239)$ is a $C_{13,13}$-group.  For $\PSL_2(239^2)$ the component $(239^2+1)/2$ is again $13^4$.  These two groups are absent from the $p=13$ row of \cite{ChenShi}.
\end{proof}

\section{Cyclotomic factors \texorpdfstring{$\Phi_3,\Phi_6,\Phi_9,\Phi_{12},\Phi_{18},\Phi_{24}$}{Phi3, Phi6, Phi9, Phi12, Phi18, Phi24}}
\begin{theorem}\label{thm:cyclo}
Let $q$ be a prime power and $n\in\{3,6,9,12,18,24\}$.  If $\Phi_n(q)=p^a$, then $a=1$, except for
\[
 \Phi_6(19)=19^2-19+1=7^3.
\]
\end{theorem}

\begin{proof}
For $n=3,6$ this is Lemma~\ref{lem:phi3}; the exceptional value $18$ in the $\Phi_3$ equation is not a prime power, whereas $19$ is.  The remaining cases follow from
\[
 \Phi_9(q)=\Phi_3(q^3),\qquad
 \Phi_{18}(q)=\Phi_6(q^3),\qquad
 \Phi_{12}(q)=\Phi_6(q^2),\qquad
 \Phi_{24}(q)=\Phi_6(q^4).
\]
None of the exceptional inputs $18$ or $19$ can be $q^3,q^2$ or $q^4$ as required.
\end{proof}

\begin{proposition}\label{prop:normalized3}\label{rem:central3}
Let $q$ be a prime power and $n\in\{3,6,9,18\}$.  If
\[
 \frac{\Phi_n(q)}3=p^a,
\]
then $a\in\{1,2\}$.  For $a=2$, the equations become, respectively,
\[
 (2q+1)^2-12p^2=-3,\qquad (2q-1)^2-12p^2=-3,
\]
\[
 (2q^3+1)^2-12p^2=-3,\qquad (2q^3-1)^2-12p^2=-3.
\]
\end{proposition}

\begin{proof}
Write $\Phi_n(q)=x^2+x+1$ with $x=q,q-1,q^3,q^3-1$, respectively.  By \cite[Lemma~1(5)]{ChenShi}, the equation $x^2+x+1=3y^a$ has no solution with $y>1$ and $a\ge3$.  Thus $a\le2$.  Completing the square gives the four displayed equations.
\end{proof}

\begin{proposition}\label{prop:normalizede6}
For every integer $q\ge2$, neither $\Phi_9(q)/3$ nor $\Phi_{18}(q)/3$ is a square in $\mathbb Q$.  Consequently, if either quotient equals $p^a$, with $p$ prime, then $a=1$.
\end{proposition}

\begin{proof}
In fact, $x^6+x^3+1=3y^2$, with $x,y\in\mathbb Q$, forces $x=1$.  If $x\ne1$, set
\[
 U=\frac{9(x^2-x+1)}{(x-1)^2},\qquad
 V=\frac{27y}{(x-1)^3}.
\]
Then
\[
 V^2=U^3-81U+243.
\]
This elliptic curve is $1296.\mathrm{k}1$ in the LMFDB (Cremona label $1296\mathrm{f}2$).  It has rank zero and trivial rational torsion \cite{LMFDB1296}; thus its only rational point is the point at infinity.  The displayed affine point is impossible.  Taking $x=q$ and $x=-q$ excludes squares.  Proposition~\ref{prop:normalized3} excludes all higher exponents, proving the final assertion.
\end{proof}

\begin{proposition}\label{prop:pell3}
Define positive integers $U_m,V_m$ by
\[
 U_m+V_m\sqrt3=(2+\sqrt3)^{2m+1},\qquad m\ge1.
\]
For $n=3,6$, all square solutions in Proposition~\ref{prop:normalized3} are obtained by retaining $p=U_m/2$ prime and imposing one of the following conditions:
\[
\begin{array}{c|c}
 n&\text{condition on the prime power }q\\ \hline
 3&q=(3V_m-1)/2\\
 6&q=(3V_m+1)/2
\end{array}
\]
\end{proposition}

\begin{proof}
In each square equation, $3$ divides $2q\pm1$.  After division by $3$, the equation is
\[
 (2p)^2-3z^2=1.
\]
The positive solutions of this Pell equation are powers of $2+\sqrt3$.  Its first coordinate is even exactly for odd powers.  The first power gives $p=1$, so $m\ge1$.  Reversing these substitutions proves the assertion.
\end{proof}

For example,
\[
 \frac{\Phi_6(23)}3=13^2,\qquad
 \frac{\Phi_3(313)}3=181^2,\qquad
 \frac{\Phi_6(847079)}3=489061^2.
\]
All six displayed bases and square roots are primes.

\section{Suzuki groups}
Let $q=2^{2m+1}$, $m\ge1$, and $t=2^m$.  The two nonprincipal factors are
\[
 q\pm\sqrt{2q}+1=2t^2\pm2t+1,
\]
and
\[
 2(q\pm\sqrt{2q}+1)=(2t\pm1)^2+1.
\]

\begin{theorem}\label{thm:suzuki}
If $q\pm\sqrt{2q}+1=p^a$, then $a=1$, except for
\[
 32-\sqrt{64}+1=25=5^2.
\]
If $q-1=p^a$, then $a=1$.
\end{theorem}

\begin{proof}
Suppose $2t^2+2\varepsilon t+1=p^a$ with $\varepsilon=\pm1$ and $a\ge2$.  Then
\[
 (2t+\varepsilon)^2+1=2p^a.
\]
Lemma~\ref{lem:x2plus1} excludes $a\ge3$, since $2t+\varepsilon=239$ would give $t=119$ or $120$.  Thus $a=2$.  Writing $p-1=2A$ and $p+1=2B$ gives
\[
 AB=2^{m-1}(2^m+\varepsilon),\qquad B=A+1.
\]
The two factors are coprime.  Since $2^m+\varepsilon$ is odd, one of $A,B$ has the form $2^{m-1}D$ and the other has the form $E$, where
\[
 DE=2^m+\varepsilon,
 \qquad
 |2^{m-1}D-E|=1.
\]
Moreover,
\[
 p^2=2t^2+2\varepsilon t+1<(\sqrt2\,t+1)^2,
\]
so $A=(p-1)/2<t/\sqrt2$ and $B=A+1<t/\sqrt2+1$.  Hence $D=1$: if $D>1$, then $D$ is odd and $2^{m-1}D\ge3\cdot2^{m-1}>t/\sqrt2+1$.  Thus $E=2^m+\varepsilon$ and
\[
 |2^{m-1}-(2^m+\varepsilon)|=1.
\]
The plus sign is impossible; the minus sign gives $m=2$, hence $q=32$ and the value $25$.  The assertion for $q-1$ follows from Lemma~\ref{lem:catalan}.
\end{proof}

\section{Small Ree groups}
Let $q=3^{2m+1}$, $m\ge1$, and $t=3^m$.  Then
\[
 q\pm\sqrt{3q}+1=3t^2\pm3t+1,
\qquad
 4(q\pm\sqrt{3q}+1)=3(2t\pm1)^2+1.
\]

\begin{theorem}\label{thm:smallree}
If $q\pm\sqrt{3q}+1=p^a$, then $a=1$.
\end{theorem}

\begin{proof}
If $a$ has an odd prime divisor $n$, Lemma~\ref{lem:reeeq} gives a contradiction.  Hence a proper power would be a square.  For the plus sign, $3t^2+3t+1$ is $5$ or $7$ modulo $8$, hence is not a square.  For the minus sign, suppose
\[
 y^2=3t^2-3t+1.
\]
Then $y^2\equiv1\pmod{3^{m+1}}$, so $y\equiv\pm1\pmod{3^{m+1}}$.  Since $0<y<2t<3^{m+1}$, one gets $y=1$, hence $t=1$, contrary to $m\ge1$.
\end{proof}

\section{Large Ree groups}
Let $q=2^{2m+1}$, $m\ge1$, $t=2^m$, and
\[
 T_\varepsilon(q)=q^2+\varepsilon q\sqrt{2q}+q+\varepsilon\sqrt{2q}+1
 =4t^4+4\varepsilon t^3+2t^2+2\varepsilon t+1,
\]
where $\varepsilon\in\{1,-1\}$.

\begin{theorem}\label{thm:largeree}
For $m\ge1$, $T_\varepsilon(q)$ is not a proper power.  Consequently $T_\varepsilon(q)=p^a$ implies $a=1$.
\end{theorem}

\begin{proof}
Set $A=2t^2+\varepsilon t+1$.  Then
\[
 A^2-T_\varepsilon(q)=3t^2,
 \qquad
 T_\varepsilon(q)-(A-1)^2=(t+\varepsilon)^2.
\]
Thus $(A-1)^2<T_\varepsilon(q)<A^2$, so $T_\varepsilon(q)$ is not a square.

Suppose $T_\varepsilon(q)=y^a$ with $a>1$.  Replacing $a$ by an odd prime divisor, we may assume $a$ odd.  Since
\[
 T_\varepsilon(q)-1=2t(2t^3+2\varepsilon t^2+t+\varepsilon)
\]
and the second factor is odd,
\[
 v_2(T_\varepsilon(q)-1)=m+1.
\]
For odd $a$, $(y^a-1)/(y-1)$ is odd, hence $v_2(y-1)=m+1$.  Write $y=1+2tk$ with $k\ge1$.  Since
\[
 T_\varepsilon(q)\le T_+(q)<(2t+1)^4\le y^4,
\]
we have $a<4$, hence $a=3$.  Reducing $y^3=T_\varepsilon(q)$ modulo $4t^2$ gives
\[
 3k\equiv t+\varepsilon\pmod{2t}.
\]
Therefore $3k\ge t-1$ and
\[
 y\ge1+\frac{2t(t-1)}3>\frac{t^2}{2}.
\]
For $t\ge8$ this yields $y^3>t^6/8\ge8t^4>T_+(q)$, a contradiction.  For $t=2,4$, the four values $37,109,793,1321$ are not cubes.
\end{proof}

There is also a divisibility refinement.  Write $q=2^h$ with $h>1$ odd and let
\[
 \chi_2(d)=(-1)^{(d^2-1)/8}.
\]
If $k,d$ are odd and $(d,6)=1$, then
\[
 T_\varepsilon(2^k)\mid T_{\varepsilon\chi_2(d)}(2^{kd}).
\]
Indeed, with
\[
 H_\varepsilon(X)=X^4+\varepsilon\sqrt2X^3+X^2+\varepsilon\sqrt2X+1
\]
one has $H_+H_-=\Phi_{24}$, and the automorphism $\zeta_{24}\mapsto\zeta_{24}^d$ sends $\sqrt2$ to $\chi_2(d)\sqrt2$.  Consequently, if $T_\varepsilon(2^h)$ is prime, then $h=3^u$ or $h=\ell\ge5$ is prime.  If $h=\ell\ge5$, only the sign $-\chi_2(\ell)$ can give a prime because $T_+(2)=13$ divides the other factor.

\section{Other exceptional groups}
Apart from the twisted groups treated above, the nonprincipal components of exceptional simple groups are built from the cyclotomic factors listed in the prime-graph tables.  Theorems~\ref{thm:cyclo} and~\ref{thm:power2} settle the unnormalized factors $\Phi_n(q)$ with $n\in\{3,6,8,9,12,18,24\}$, with $\Phi_8(q)=q^4+1$ here restricted to even characteristic.  Proposition~\ref{prop:normalizede6} also settles the normalized factors for $E_6$ and ${}^2E_6$.  The remaining exceptional equations are therefore the $E_8$ equations
\[
 \Phi_{15}(q)=p^a,\qquad
 \Phi_{20}(q)=p^a,\qquad
 \Phi_{30}(q)=p^a.
\]
Here
\[
 \Phi_{20}(q)=\Phi_{10}(q^2)=\frac{q^{10}+1}{q^2+1},
 \qquad
 \Phi_{30}(q)=\Phi_{15}(-q),
\]
so these are again positive- and negative-base Nagell--Ljunggren type problems.

The following restriction on the $\Phi_{20}$ equation has an independent proof.
\begin{proposition}\label{prop:phi20restrictions}
Let $s,p$ be primes and let $f,a\ge1$.  If
\[
 \Phi_{20}(s^f)=p^a,
\]
then
\[
 f=2^i5^j\quad(i,j\ge0),\qquad
 \operatorname{ord}_p(s)=20f,\qquad
 a\text{ is odd},\qquad a\rad(a)\mid s-1.
\]
In particular, if $s<100$, then $a=1$.
\end{proposition}

\begin{proof}
Write $f=f_0h$, where $f_0=2^i5^j$ and $(h,10)=1$.  The identity
\[
 \Phi_{20}(X^f)=\prod_{d\mid h}\Phi_{20f_0d}(X)
\]
and Zsigmondy's theorem \cite{Zsigmondy} give a distinct primitive prime divisor for every factor on the right, since all its indices exceed $6$.  Thus $h=1$ and the unique prime divisor $p$ has $\operatorname{ord}_p(s)=20f$.

Set $q=s^f$ and $F(q)=\Phi_{20}(q)$.  If $q$ is even, then $F(q)$ lies strictly between the squares of $q^4-q^2/2$ and $q^4-q^2/2+1$.  If $q$ is odd, it lies strictly between the squares of $q^4-(q^2+1)/2$ and $q^4-(q^2-1)/2$.  Hence $a$ is odd.

Let $t$ be a prime divisor of $a$ and write $F(q)=Y^t$.  First, $t\mid s-1$.  Otherwise,  If $t\ne s$, the power map $z\mapsto z^t$ is an automorphism of $(\mathbb Z/q^2\mathbb Z)^\times$.  Since $F(q)\equiv1\pmod{q^2}$, we have $Y=1+kq^2$ with $k\ge1$.  For $t\ge5$ this contradicts $F(q)<q^8$.  If $t=3$, reduction modulo $q^4$ gives
\[
 3k\equiv-1\pmod{q^2},\qquad
 \frac{q^2-1}{3}\le k<q^{2/3},
\]
which is impossible for $q\ge4$.  The remaining case $q=2$ is excluded by $5^3<205<6^3$.

Now suppose $t=s$.  The identity
\begin{equation}\label{eq:phi20minusone}
 F(q)-1=q^2(q^2-1)(q^4+1)
\end{equation}
and LTE give $v_s(Y-1)=2f-1$.  Thus $Y\ge s^{2f-1}+1$, contrary to $Y^s< s^{8f}$ whenever $s(2f-1)\ge8f$.  This covers $s\ge11$, as well as $s=7$, $f\ge2$, and $s=5$, $f\ge3$.  For $s=5$ and $f=1,2$, the values $F(5)$ and $F(25)$ are respectively $6$ and $9$ modulo $11$, whereas fifth powers modulo $11$ are $0,\pm1$.  For $s=7$, $f=1$, we have $F(7)\equiv15\pmod{29}$, whereas seventh powers modulo $29$ belong to $\{0,\pm1,\pm12\}$.  Finally, if $s=3$, the restriction $f=2^i5^j$ implies $3\nmid f$.  Hence $q^2\equiv2$ or $4\pmod7$, and $F(q)\equiv4$ or $2\pmod7$, neither of which is a cube.  This proves $t\mid s-1$ in every case.

For such a prime $t$, equation~\eqref{eq:phi20minusone} gives
\[
 v_t(F(q)-1)=v_t(s-1)+v_t(f).
\]
If $t\ne5$, then $t\nmid f$.  Taking $d=\operatorname{ord}_t(p)$, we have $d\mid a$ and $(d,t)=1$, so LTE yields
\[
 v_t(F(q)-1)=v_t(p^d-1)+v_t(a)\ge1+v_t(a).
\]
If $t=5$, the congruence $p\equiv1\pmod{20f}$ gives
\[
 v_5(F(q)-1)=v_5(p-1)+v_5(a)\ge1+v_5(f)+v_5(a).
\]
Thus $v_t(a)\le v_t(s-1)-1$ for every $t\mid a$, proving $a\rad(a)\mid s-1$.

If $s<100$ and $a>1$, this divisibility leaves only $s\in\{19,37,73\}$ and $a=3$.  Each of these primes is congruent to $\pm2$ or $\pm3$ modulo $7$.  Since $3\nmid f$, the same congruence calculation gives $F(q)\equiv2$ or $4\pmod7$, a contradiction.
\end{proof}

The unrestricted $\Phi_{20}$ equation is not resolved here.

\begin{proposition}\label{prop:phi1530restrictions}
Let $n\in\{15,30\}$, let $s,p$ be primes, and let $f,a\ge1$. If
$\Phi_n(s^f)=p^a$, then
\[
 \rad(f)\mid n,\qquad \ord_p(s)=nf,\qquad
 a\text{ is odd},\qquad a\rad(a)\mid s-1.
\]
In particular, $a=1$ if $s<100$.
\end{proposition}

\begin{proof}
As in Proposition~\ref{prop:phi20restrictions}, write $f=f_0h$, where
$\rad(f_0)\mid n$ and $(h,n)=1$. The factorization
$\Phi_n(X^f)=\prod_{d\mid h}\Phi_{nf_0d}(X)$ and Zsigmondy's theorem
force $h=1$ and $\ord_p(s)=nf$.

Let $q=s^f$, and write $x=q$ if $n=15$ and $x=-q$ if $n=30$. Set
\[
 F(X)=\Phi_{15}(X)=X^8-X^7+X^5-X^4+X^3-X+1.
\]
The estimate $0<F(x)<2q^8$ allows squares and odd prime exponents
$t$ not dividing $s-1$. The finite ranges used below are verified at the
end of the proof.

For squares, let $B=128x^4-64x^3-16x^2+56x-37$. Direct expansion gives
\[
 128^2F(x)-B^2=13440x^3-4320x^2-12240x+15015.
\]
For $q\ge64$, $B>126q^4$ and the absolute value of the right side is
less than $13520q^3$. Consequently
$|128\sqrt{F(x)}-B|<3$. Since $B\equiv3\pmod8$, this excludes an integer
square root. The smaller values are included in the finite verification.

Suppose next that $F(x)=Y^t$ for an odd prime $t\nmid s(s-1)$.
The power map on $(\mathbb Z/q\mathbb Z)^\times$ gives $Y\equiv1\pmod q$,
so $Y\ge q+1$. Since $Y^t<2q^8$, we have $t\in\{3,5,7\}$.
Write $u=Y-1$. If $t=5$ or $7$, reduction modulo $q^2$ gives
$t u+x\equiv0\pmod{q^2}$. For $q\ge4096$,
\[
 0<t u+x<14q^{8/5}+q<q^2,
\]
a contradiction. If $t=3$, reduction modulo $q^3$ gives
$3u+3u^2+x\equiv0\pmod{q^3}$. Since $3u\equiv-x\pmod{q^2}$, it follows that
$9u+3x+x^2\equiv0\pmod{q^3}$. For $q\ge4096$,
\[
 0<9u+3x+x^2<\tfrac{27}{2}q^{8/3}+3q+q^2<q^3,
\]
again a contradiction.

It remains to exclude $t=s$ for odd $s$. The equality
$v_s(F(x)-1)=f$ and LTE imply $v_s(Y-1)=f-1$, so $f\ge2$.
For $s\ge5$, let $U=1-x/s$. The binomial expansion gives
\[
 v_s(U^s-F(x))=2f-1,
\]
since the quadratic term has this valuation and all higher terms have
larger valuation. Both $U$ and $Y$ are $1$ modulo $s$, so LTE gives
$v_s(Y-U)=2f-2$. In particular,
\[
 0<s^{2f-2}\le |Y-U|<\tfrac32 s^{8f/s}+s^{f-1}+1.
\]
The right side is less than $s^{2f-2}$ for $s=5$, $f\ge6$; for $s\ge7$,
$f\ge3$; and for $s\ge11$, $f\ge2$. Indeed, after division by $s^{2f-2}$,
the first term is at most $(3/2)5^{-2/5}$, $(3/2)7^{-4/7}$,
and $(3/2)11^{-6/11}$, respectively, and the remaining terms are at most
$s^{1-f}+s^{2-2f}$.

For $s=3$, take $U=1-x/3-x^2/9$. Expansion gives
\[
 U^3-F(x)=-x^8+x^7-\frac{x^6}{729}-\frac{82x^5}{81}
              +x^4-\frac{22x^3}{27}.
\]
For $f\ge2$, the last term has strictly smallest $3$-adic valuation,
namely $3f-3$. LTE gives $v_3(Y-U)=3f-4$. If $f\ge15$, then
\[
 0<\frac{q^3}{81}\le |Y-U|<\tfrac32 q^{8/3}+\frac{q^2}{9}
                     +\frac q3+1<\frac{q^3}{81},
\]
a contradiction.

The following finite verification completes these exclusions. In each row,
$N=F(x)$ and $k$ is the unique integer with $k^t\le N<(k+1)^t$.
The last column counts the equalities $k^t=N$.
\begin{center}
\small
\begin{tabular}{lllrr}
\hline
$t$ & $x$ & Range & Values & Equalities\\
\hline
$2,3,5,7$ & $x$ & $2\le |x|\le4095$ & $8188$ each & $0$\\
$3$ & $\pm3^f$ & $2\le f\le14$ & $26$ & $0$\\
$5$ & $\pm5^f$ & $2\le f\le5$ & $8$ & $0$\\
$7$ & $\pm7^2$ & & $2$ & $0$\\
\hline
\end{tabular}
\end{center}
All entries are obtained by integer arithmetic: starting with $L=1$ and
$H=2$, double $H$ until $H^t>N$; then bisect $[L,H]$, replacing $L$ by the
midpoint if its $t$th power is at most $N$, and replacing $H$ otherwise.
Stop when $H-L=1$ and compare $L^t$ with $N$. Thus this finite calculation
has no numerical precision assumption.

Thus $a$ is odd and each prime $t\mid a$ divides $s-1$.
For either $n$, $\Phi_n(1)=1$ and $\Phi_n'(1)=4$. As $t$ is odd,
Taylor expansion and LTE give
\[
 v_t(p^a-1)=v_t(s-1)+v_t(f).
\]
Write $a=t^bc$ with $(t,c)=1$. Since $p^a\equiv1\pmod t$,
$p^c\equiv1\pmod t$ and
$v_t(p^a-1)=v_t(p^c-1)+b$. If $t\mid n$, then $nf\mid p-1$ gives
$v_t(p^c-1)\ge1+v_t(f)$. Otherwise $t\nmid f$, and the same inequality
holds. Hence $b\le v_t(s-1)-1$, proving $a\rad(a)\mid s-1$.

For $s<100$, only $(s,a)=(19,3),(37,3),(73,3)$ can satisfy this divisibility
with $a>1$. To exclude these cases, let $\ell_1,\ldots,\ell_k$ be the primes
in the following table and let $m$ be the least common multiple of the
orders of $s$ modulo these primes. Let $D$ be the set of residues modulo
$m$ generated from $1$ by multiplication by the prime divisors of $n$.
This is exactly the set of possible residues of $f$. For each $\ell_i$,
retain only those $e\in D$ for which $F(\varepsilon s^e)$ is a cube
modulo $\ell_i$, where $\varepsilon=1$ for $n=15$ and $-1$ for $n=30$.
The table gives the successive cardinalities, starting with $|D|$.
\begin{center}
\small
\begin{tabular}{rrrlc}
\hline
$s$ & $n$ & $m$ & Primes $\ell_i$ & Cardinalities\\
\hline
19 & 15 & 48 & 577 & $12,0$\\
19 & 30 & 351 & 487,79 & $168,24,0$\\
37 & 15 & 34 & 103 & $16,0$\\
37 & 30 & 476 & 103,673 & $192,24,0$\\
73 & 15 & 24 & 97 & $6,0$\\
73 & 30 & 408 & 103,97 & $176,12,0$\\
\hline
\end{tabular}
\end{center}
The entries require only multiplication of residues and comparison with
$\{j^3\bmod\ell_i:0\le j<\ell_i\}$. Since every final set is empty,
the exclusions hold for every admissible $f$.
\end{proof}

\begin{lemma}\label{lem:phi1530cube}
For every integer $z\ge2$, neither $\Phi_{15}(z^3)$ nor $\Phi_{30}(z^3)$ is a cube.
\end{lemma}

\begin{proof}
Write $F(X)=\Phi_{15}(X)$ and let $\varepsilon\in\{1,-1\}$. Set
$B=9z^8-3\varepsilon z^5-z^2$. Direct expansion gives
\[
\begin{split}
729F(\varepsilon z^3)-B^3={}&594\varepsilon z^{15}-729z^{12}
 +738\varepsilon z^9+z^6-729\varepsilon z^3+729.
\end{split}
\]
For $z\ge8$, the leading term dominates the sum of the remaining terms, and the absolute value of this expression is less than $729z^{15}$. Both $B/9$ and $F(\varepsilon z^3)^{1/3}$ exceed $8z^8/9$. (For the latter, use $F(\varepsilon z^3)\ge z^{24}-7z^{21}$.) Factoring the difference of cubes therefore gives
\[
0<\left|F(\varepsilon z^3)^{1/3}-\frac{B}{9}\right|
 <\frac{27}{64z}<\frac19.
\]
Since $B$ is integral, the cube root is not an integer. For $2\le z\le7$, comparison with consecutive integer cubes excludes all twelve values, using the integer bisection described in the preceding proof.
\end{proof}

\begin{corollary}\label{cor:e8smallchar}
Let $s<300$ and $p$ be primes, $f\ge1$, and $n\in\{15,20,30\}$. If $\Phi_n(s^f)=p^a$, then $a=1$.
\end{corollary}

\begin{proof}
By Propositions~\ref{prop:phi20restrictions} and~\ref{prop:phi1530restrictions}, it suffices to consider $100\le s<300$ and an odd prime $t\mid a$ such that $t^2\mid s-1$. All such pairs $(s,t)$ occur in the table below. For each index $n$, the listed primes $\ell$ give congruences excluding $t$th powers for every possible $f$.
\begin{center}
\small
\begin{tabular}{rrlll}
\hline
$s$ & $t$ & $n=15$ & $n=20$ & $n=30$\\
\hline
101&5&41&211&71\\
109&3&79,157&7&7\\
127&3&43&13&103,2551\\
151&5&401&701&3511,2341\\
163&3&73&7&7\\
181&3&1777&31&421,1951\\
197&7&547&29&29\\
199&3&79&7&79\\
251&5&211&491&5701\\
271&3&73&7&691,967\\
\hline
\end{tabular}
\end{center}
Here are the details of the finite congruence calculation. For each entry let $m$ be the least common multiple of the orders of $s$ modulo the listed primes. Start with $D=\{1\bmod m\}$ and close $D$ under multiplication by the prime divisors of $n$. In the two entries with $n=30$ and $s=109,163$, omit the multiplier $3$, by Lemma~\ref{lem:phi1530cube}. For each listed prime $\ell$, replace $D$ by
\[
 \{e\in D:\Phi_n(s^e)\bmod\ell\in\{j^t\bmod\ell:0\le j<\ell\}\}.
\]
All thirty final sets are empty. These calculations can be reproduced by repeated multiplication of residues modulo $m$ until the set stops growing, followed by modular polynomial evaluation. The field degree has no prime divisors outside those of $n$, so every possible field degree has a residue in the initial set $D$. Thus the calculation imposes no upper bound on $f$.
\end{proof}

\section{Sporadic groups}
For sporadic groups no Diophantine equation remains.  The isolated odd primes are read from the prime graphs (equivalently, from the element orders in the \emph{Atlas} \cite{Atlas}):
\[
\begin{array}{c|l@{\qquad}c|l}
M_{11}&5,11&J_4&23,29,31,37,43\\
M_{12}&11&HS&7,11\\
M_{22}&5,7,11&McL&11\\
M_{23}&11,23&Suz&11,13\\
M_{24}&11,23&He&17\\
J_1&7,11,19&Ru&29\\
J_2&7&O'N&11,19,31\\
J_3&17,19&Ly&31,37,67\\
Co_1&23&Co_2&11,23\\
Co_3&23&Fi_{22}&13\\
Fi_{23}&17,23&Fi'_{24}&17,23,29\\
HN&19&Th&19,31\\
B&31,47&M&41,59,71
\end{array}
\]
Each sporadic group is a $C_{pp}$-group exactly for the primes displayed in its row.

\section{Linear and unitary Nagell--Ljunggren families}
Let $r$ be an odd prime.  The essential linear and unitary components have the form
\[
 \frac{q^r-1}{(q-1)(r,q-1)},
 \qquad
 \frac{q^r+1}{(q+1)(r,q+1)}.
\]
Since
\[
 \frac{q^r+1}{q+1}=\frac{(-q)^r-1}{-q-1},
\]
the two signs belong to the same Nagell--Ljunggren framework.  If the central divisor $r$ occurs, Lemma~\ref{lem:lte} shows that its valuation is exactly one, so the normalized equation is
\begin{equation}\label{eq:normalizedNL}
 \frac{x^r-1}{x-1}=r y^a,\qquad r\mid x-1.
\end{equation}
For the general Nagell--Ljunggren equation and its reductions, see \cite{BugeaudMihailescu}.  The unnormalized equation
\begin{equation}\label{eq:NL}
 \frac{x^r-1}{x-1}=y^a
\end{equation}
contains the familiar value
\[
 \frac{3^5-1}{3-1}=11^2,
\]
while the negative-base rank-three case gives
\[
 \frac{19^3+1}{19+1}=7^3.
\]
For $r=3$, the unnormalized equation is settled by Lemma~\ref{lem:phi3}.  The available Nagell--Ljunggren results settle the small prime indices needed here.

\begin{proposition}\label{prop:smallpositiveNL}
Let $r\in\{5,7,11,13,17,19\}$ and let $x,y,a$ be integers with
$x>1$, $y>1$ and $a>1$.  If
\[
 \Phi_r(x)=y^a,
\]
then $(r,x,y,a)=(5,3,11,2)$.
In particular, the only proper prime-power value $\Phi_r(q)=p^a$ for these
indices and prime powers $q$ is $\Phi_5(3)=11^2$.
\end{proposition}

\begin{proof}
If $x\equiv1\pmod r$, then $v_r(\Phi_r(x))=1$, which excludes a proper
power.  Thus $x\not\equiv1\pmod r$.
Suppose an odd prime $t$ divides $a$, and write $Y=y^{a/t}$.  For $t\ne r$,
the equation $\Phi_r(x)=Y^t$ is excluded by
Chen--Mih\u{a}ilescu \cite[Theorem~1.2]{ChenMihailescu}, since $h_r^-=1$
for the listed primes and $x>0$.  For $t=r$, the diagonal result
\cite{MihailescuDiagonal} excludes it.  Hence $a$ is a power of $2$.
Writing $Y=y^{a/2}$, Ljunggren's square theorem, recalled in \cite[p.~257]{BMR}, gives $r=5$, $x=3$ and
$Y=11$; the other square solution has index $4$.  Since $11$ is prime,
we obtain $a=2$ and $y=11$.
\end{proof}

\begin{proposition}\label{prop:negativesquares}
For every odd prime $r$ and integer $q>1$, the number $\Phi_{2r}(q)$ is not a square.  Consequently, if $\Phi_{2r}(q)=y^a$ with $y>1$, then $a$ is odd.
\end{proposition}

\begin{proof}
Ljunggren's square theorem, in the signed form recalled in \cite[Lemma~3]{Pollack}, states that
\[
 \frac{x^n-1}{x-1}=Y^2,\qquad |x|>1,\quad n>2,\quad Y>0,
\]
has only the solutions $(x,n,Y)=(7,4,20)$ and $(3,5,11)$.  Neither has negative $x$.  Since $\Phi_{2r}(q)=\Phi_r(-q)$, the assertion follows by taking $x=-q$ and $n=r$.
\end{proof}

The central divisor permits a stronger conclusion at small prime indices.

\begin{proposition}\label{prop:normalizedodd}
Let $r\in\{5,7,11,13,17,19\}$, let $x$ be an integer with $|x|>1$ and
$x\equiv1\pmod r$, and suppose
\[
 \frac{\Phi_r(x)}r=y^a,\qquad y>1.
\]
Then $a$ is a power of $2$.
\end{proposition}

\begin{proof}
Suppose an odd prime $t$ divides $a$ and set $Y=y^{a/t}$.  Then
$\Phi_r(x)=rY^t$.  For $t\ne r$, Dupuy's theorem
\cite[Theorem~1.1]{Dupuy} excludes this equation, since $h_r^-=1$ for the
listed primes.  This theorem applies to integers $x$ of either sign.
For $t=r$, the diagonal result of Mih\u{a}ilescu
\cite{MihailescuDiagonal} excludes the equation.  Therefore $a$ has no
odd prime divisor.
\end{proof}

\begin{theorem}\label{prop:r7}
Let $r\in\{5,7,11,13,17\}$, let $x$ be an integer with $|x|>1$ and
$x\equiv1\pmod r$, and suppose
\[
 \frac{\Phi_r(x)}r=y^a,\qquad y>1.
\]
Then $a=1$.
\end{theorem}

\begin{proof}
By Proposition~\ref{prop:normalizedodd}, a proper power would be a square.  For $r\in\{11,13,17\}$, Ivorra \cite[Theorem~2]{Ivorra} proves that the only affine rational points on
\[
 rY^2=\Phi_r(x)
\]
are $(x,Y)=(1,\pm1)$.  These are excluded by $|x|>1$.  The cases $r=5,7$ follow from the following explicit elliptic-curve arguments.

Suppose first that $r=5$ and $\Phi_5(x)=5Y^2$, where $Y>0$.  Put $t=1/(x-1)$ and define
\[
 u=5t^2+5t+\tfrac52-5Yt^2,\qquad X=10u,\qquad Z=50u(2t+1).
\]
Direct substitution, using $5Y^2=x^4+x^3+x^2+x+1$, gives
\[
 Z^2=X^3-25X^2+125X.
\]
This curve has conductor $200$; its minimal model $V^2=U^3-U^2-83U-88$ (obtained by $U=X-8$, $V=Z$) is the elliptic curve 200.d2 in the LMFDB \cite{LMFDB200}, which has rank $0$ and rational torsion of order $2$.  Its only rational points are therefore $O$ and the $2$-torsion point $(U,V)=(-8,0)$, i.e.\ $(X,Z)=(0,0)$.  (The same curve is returned by the PARI/GP command \texttt{ellfromeqn} applied to the quartic $(5Y)^2=5\Phi_5(x)$.)  The point constructed above is affine, so $X=0$, i.e.\ $u=0$.  But
\[
 u\cdot\bigl(5t^2+5t+\tfrac52+5Yt^2\bigr)=\bigl(5t^2+5t+\tfrac52\bigr)^2-25Y^2t^4=\tfrac54,
\]
again by $5Y^2=\Phi_5(x)$ and $t=1/(x-1)$; hence $u\ne0$, a contradiction.

For $r=7$, suppose $\Phi_7(x)=7Y^2$ and define
\[
 u=\frac{x}{(x-1)^2},\qquad v=\frac{Y}{(x-1)^3}.
\]
The identity
\[
 \Phi_7(x)=(x-1)^6(7u^3+14u^2+7u+1)
\]
gives $v^2=u^3+2u^2+u+1/7$.  Thus
\[
 U=49u+33,\qquad V=343v
\]
is an affine rational point on
\[
 V^2=U^3-U^2-800U+8359.
\]
This curve is 784.c1 in the LMFDB \cite{LMFDB784}.  Its rank and rational
torsion are both trivial, so its only rational point is $O$, again a
contradiction.
\end{proof}

\begin{corollary}\label{cor:normalized57}
For $r\in\{5,7,11,13,17\}$ and an integer $q>1$, neither
\[
 \frac{\Phi_r(q)}r\quad(q\equiv1\pmod r),
 \qquad
 \frac{\Phi_{2r}(q)}r\quad(q\equiv-1\pmod r)
\]
is a proper power.
\end{corollary}

\begin{proof}
Apply Theorem~\ref{prop:r7} with $x=q$ and $x=-q$, respectively.
\end{proof}

\begin{remark}\label{rem:negative7}
The exception for negative $x$ and $r<29$ in the theorem of
Chen--Mih\u{a}ilescu \cite{ChenMihailescu} concerns the unnormalized equation.
For the normalized equation, Dupuy's theorem applies to either sign of $x$.
\end{remark}

\begin{proposition}\label{prop:nlfield}
Let $r\ge5$ be a prime, $q=s^f$ with $s$ prime, and $n\in\{r,2r\}$.
Suppose $\Phi_n(q)/d=p^a$, where $d=(r,q-1)$ if $n=r$ and
$d=(r,q+1)$ if $n=2r$, and $p$ is prime. Then
$\rad(f)\mid n$ and $\ord_p(s)=nf$. In the unnormalized unitary case
$d=1$, every prime $t\mid a$ with $t\nmid s(s-1)$ satisfies $t<r$.
\end{proposition}

\begin{proof}
Write $f=f_0h$ with $\rad(f_0)\mid n$ and $(h,n)=1$. By the cyclotomic
factorization and Zsigmondy's theorem, each factor $\Phi_{nf_0e}(s)$,
$e\mid h$, has a distinct primitive prime divisor. None is $r$, since
its multiplicative order is a multiple of $r$. The quotient therefore
has at least as many distinct prime divisors as $h$ has divisors, so
$h=1$ and $\ord_p(s)=nf$.

If $n=2r$ and $d=1$, let $Y=p^{a/t}$. Then
$Y^t=\Phi_{2r}(q)\equiv1\pmod q$, and the power map modulo $q$ gives
$Y\equiv1\pmod q$ for $t\nmid s(s-1)$. But
$\Phi_{2r}(q)<q^{r-1}$, so $Y>q$ forces $t<r$.
\end{proof}

\begin{proposition}\label{prop:normalized19residue}
Let $q=s^f$ be a prime power. If $\Phi_{19}(q)/19$ is an integral square, then $q\equiv1\pmod{152}$. If $\Phi_{38}(q)/19$ is an integral square, then $q\equiv151\pmod{152}$. If the square is a power of a single prime $p$, then in either case $f=19^j$ for some $j\ge0$ and $p\equiv1\pmod{38f}$. The respective congruences modulo $152$ also hold for $s$. Moreover, writing $x=q$ or $-q$ and $u=s$ or $-s$, respectively, we have
\[
 x\equiv1\pmod{1064},\qquad x\equiv0,\pm1\pmod5,
 \qquad x\equiv1,\pm5\pmod{13}.
\]
If the square is a prime power, these conditions also hold with $x$ replaced by $u$ (and $u\not\equiv0\pmod5$).
\end{proposition}

\begin{proof}
Write $x=q$ or $x=-q$, respectively.  Then $x\equiv1\pmod{19}$ and $\Phi_{19}(x)=19Y^2$.  If $q=2^f$ with $f\ge3$, the left side is $1$ modulo $8$; for $f=2$, it is $5$ modulo $8$.  Both contradict $19Y^2\equiv3\pmod8$, since $Y$ is odd.  For $f=1$, neither $x=2$ nor $x=-2$ is $1$ modulo $19$.  Thus $q$ is odd.  Now $\Phi_{19}(x)\equiv2+x\pmod8$, so $x\equiv1\pmod8$.  Together with the congruence modulo $19$, this gives $x\equiv1\pmod{152}$. If the square is a prime power, Proposition~\ref{prop:nlfield} gives $f=19^j$ in the linear case and $f=2^i19^j$ in the unitary case. In the latter case $q\equiv-1\pmod{19}$ and $-1$ is not a square modulo $19$, so $i=0$. Now $f$ is odd and $19^j\equiv1\pmod{18}$. Thus $q\equiv s\pmod{8}$ and $q\equiv s\pmod{19}$, giving the assertion for $s$. The order of $s$ modulo $p$ is $19f$ or $38f$, respectively, and $p$ is odd; hence $38f\mid p-1$.

For the further congruences, reduce $\Phi_{19}(x)=19Y^2$ modulo $5,7,13$. Substitution of the residues gives, respectively, the sets $\{0,1,4\}$, $\{1\}$, and $\{1,5,8\}$ of possible residues of $x$. These follow by summing $1+x+\cdots+x^{18}$ and comparing with $19$ times the squares modulo the indicated prime. Since $7$ is coprime to $152$, we obtain $x\equiv1\pmod{1064}$. In the prime-power case $x=u^f$ with $f=19^j$. Raising to the $f$th power is an automorphism of the multiplicative groups modulo $5,7,13$, and the permitted nonzero residues in each of the three sets form a subgroup or the union of the identity and the elements of order $4$. Thus the same residues are necessary for $u$. The condition modulo $152$ excludes $s=5$.
\end{proof}

\section{Status of the classification and residual problems}\label{sec:residual}
The preceding results leave three distinct types of arithmetic questions.  Keeping them separate is useful: only the first group consists of unresolved fixed-index equations in the present classification.

\medskip
\noindent\textit{Five unresolved fixed-index equations.}
Exactly five fixed-index proper-power equations remain:
\begin{align}
 \frac{\Phi_{19}(q)}{19}&=p^2, & q&\equiv1\pmod{19}, \label{eq:open19plus}\\
 \frac{\Phi_{38}(q)}{19}&=p^2, & q&\equiv-1\pmod{19}, \label{eq:open19minus}\\
 \Phi_{15}(q)&=p^a, && a>1, \label{eq:open15}\\
 \Phi_{20}(q)&=p^a, && a>1, \label{eq:open20}\\
 \Phi_{30}(q)&=p^a, && a>1. \label{eq:open30}
\end{align}
For \eqref{eq:open19plus} and \eqref{eq:open19minus}, Proposition~\ref{prop:normalized19residue} gives
\[
 q\equiv1\pmod{1064}\quad\text{or}\quad q\equiv-1\pmod{1064},
\]
respectively, together with the additional congruences modulo $5$ and $13$.  If $q=s^f$ and the square is a power of one prime, then $f=19^j$ and the same congruence conditions hold for the signed base $\pm s$.

For \eqref{eq:open15}--\eqref{eq:open30}, Propositions~\ref{prop:phi20restrictions} and~\ref{prop:phi1530restrictions} show that, writing $q=s^f$ with $s$ prime,
\[
 s\ge300,\qquad \rad(f)\mid n,\qquad \ord_p(s)=nf,
\]
and that $a$ is odd with
\[
 a\rad(a)\mid s-1.
\]
Thus the fixed-index classification is complete once these five equations are excluded or solved.

\medskip
\noindent\textit{Variable-index Nagell--Ljunggren families.}
Higher-rank linear and unitary groups lead to
\begin{equation}\label{eq:open-variable}
 \frac{q^r-1}{q-1}=p^a,
 \qquad
 \frac{q^r+1}{q+1}=p^a,
 \qquad r\ge5\text{ prime}.
\end{equation}
The first equation is settled for $r\le19$ by Proposition~\ref{prop:smallpositiveNL}.  In the second equation, Proposition~\ref{prop:negativesquares} excludes squares, so any proper power has odd exponent.  Proposition~\ref{prop:nlfield} further restricts the field degree and the possible exponents.  These variable-index equations are not included in the count of five above.

The corresponding normalized central-divisor equations are
\begin{equation}\label{eq:open-normalized-variable}
 \frac{q^r-1}{r(q-1)}=p^a,
 \qquad
 \frac{q^r+1}{r(q+1)}=p^a.
\end{equation}
Theorem~\ref{prop:r7} settles both signs for $r=5,7,11,13,17$.  At $r=19$ they reduce precisely to \eqref{eq:open19plus} and \eqref{eq:open19minus}.

\medskip
\noindent\textit{Parametrized Pell branches.}
The equations $\Phi_3(q)/3=p^2$ and $\Phi_6(q)/3=p^2$ are described by the Pell parametrization in Proposition~\ref{prop:pell3}.  Likewise, the square branch of Theorem~\ref{thm:power2} is
\[
 q^2-2p^2=-1.
\]
These are not unresolved Diophantine equations in the same sense as \eqref{eq:open19plus}--\eqref{eq:open30}; the remaining question is which parametrized terms have $q$ a prime power and $p$ prime, and whether infinitely many such terms occur.

For reference, the fixed-index status is summarized below.  The variable-index families \eqref{eq:open-variable} and \eqref{eq:open-normalized-variable} are excluded from this count.
\begin{center}
\small
\begin{tabular}{p{0.48\textwidth}p{0.44\textwidth}}
\hline
Component equation & Proper prime-power status\\
\hline
$\Phi_n(q)$, $n=3,6,9,12,18,24$ & Only $\Phi_6(19)=7^3$\\[2pt]
$\Phi_r(q)$, $r=5,7,11,13,17,19$ & Only $\Phi_5(3)=11^2$\\[2pt]
$\Phi_r(\pm q)/r$, $r=5,7,11,13,17$ & None\\[2pt]
$\Phi_9(q)/3$, $\Phi_{18}(q)/3$ & None\\[2pt]
$\Phi_3(q)/3$, $\Phi_6(q)/3$ & Pell-parametrized square branches\\[2pt]
$\Phi_{19}(q)/19$, $\Phi_{38}(q)/19$ & Two square equations remain\\[2pt]
$\Phi_{15}(q)$, $\Phi_{20}(q)$, $\Phi_{30}(q)$ & Three equations remain; none in characteristic $<300$\\
\hline
\end{tabular}
\end{center}

The unresolved part of the fixed-index classification is therefore exactly \eqref{eq:open19plus}--\eqref{eq:open30}.  The broader unrestricted classification also requires the variable-index families in \eqref{eq:open-variable} and \eqref{eq:open-normalized-variable}.

\section*{Acknowledgements}
The second author was supported in part by Simons Foundation Award No.~918096.  OpenAI's ChatGPT was used for mathematical exploration and editorial assistance.  The authors checked the final arguments and are responsible for the contents of the paper.  The ranks and torsion subgroups of the three elliptic curves in Proposition~\ref{prop:normalizede6} and Theorem~\ref{prop:r7}, the finite verifications in Proposition~\ref{prop:phi1530restrictions}, and the congruence tables in Proposition~\ref{prop:phi1530restrictions} and Corollary~\ref{cor:e8smallchar} can be reproduced with PARI/GP and the short scripts supplied as ancillary files.

\end{document}